\documentclass[10pt]{article}
\usepackage{amsmath,amssymb,amsthm,mathtools,bm}
\usepackage{booktabs}
\usepackage{tabularx}
\usepackage{graphicx}
\usepackage{xcolor}
\usepackage[colorlinks=true,linkcolor=blue,citecolor=blue,urlcolor=blue]{hyperref}

\newcommand{\R}{\mathbb{R}}
\newcommand{\E}{\mathbb{E}}
\newcommand{\PP}{\mathbb{P}}

\newcommand{\cP}{\mathcal{P}}
\newcommand{\cH}{\mathcal{H}}
\newcommand{\cE}{\mathcal{E}}
\newcommand{\cF}{\mathcal{F}}
\newcommand{\cM}{\mathcal{M}}
\newcommand{\cJ}{\mathcal{J}}

\newcommand{\norm}[1]{\left\lVert #1\right\rVert}
\newcommand{\op}[1]{\left\lVert #1\right\rVert_{\mathrm{op}}}
\newcommand{\tr}{\operatorname{tr}}
\newcommand{\rank}{\operatorname{rank}}

\newcommand{\PsiQ}{\Psi}
\newcommand{\GammaQ}{\Gamma}
\newcommand{\lambdaK}{\lambda_K}
\newcommand{\Cstar}{C_\star}
\newcommand{\hzero}{h_0}
\newcommand{\Ceff}{C_\star^{\mathrm{eff}}}
\newcommand{\thetastar}{\theta_\star}
\newcommand{\Zhat}{\widehat{Z}}

\newcommand{\Ghat}{\widehat{G}}
\newcommand{\thetahat}{\widehat{\theta}}
\newcommand{\dId}{d_{\mathrm{id}}}

\newcommand{\RH}{R_{\cH}}
\newcommand{\Rfull}{R_{\mathrm{full},\cH}}
\newcommand{\LH}{L_{\cH}}
\newcommand{\AH}{A_{\cH}}

\theoremstyle{plain}
\newtheorem{theorem}{Theorem}
\newtheorem{lemma}{Lemma}
\newtheorem{corollary}{Corollary}
\newtheorem{proposition}{Proposition}
\theoremstyle{remark}
\newtheorem{remark}{Remark}
\newtheorem*{remark*}{Remark}

\graphicspath{{figures/}}

\title{\bf End-to-End Minimax Limits for Calibrated Cold-Start Prediction\\
from Sparse Low-Rank Histories}
\author{Juan Xia\\
Shanghai Pudong Open Computing Innovation Center\\
\texttt{triaidteam@spocic.ac.cn}}
\date{}

\begin{document}
\maketitle

\begin{abstract}
\sloppy
We study the statistical limits of \emph{cold-start intervention prediction}:
after observing noisy outcomes on a reference population of subjects and
interventions, one must predict the outcome of a new intervention---whose
parameter has no reference-system history (only partial calibration
coverage)---on held-out subjects with no target-arm outcomes. The data is low-rank
$D=Z\Theta^\top$, and the central question is how the prediction objective
differs from a full latent-state reconstruction objective. We show that the two
losses expose different geometry: prediction is sensitive only to the
\emph{task-relevant direction} of the state, and its minimax normalized risk is
governed by two irreducible bottlenecks in the model class studied here:
$\Psi = p\lambda_K^2/(\sigma^2(N+A))$, the \emph{state identifiability}, and
$\Gamma = C_\star^{\rm eff}\|\theta_\star\|^2/(K\sigma^2)$, the \emph{response
estimation} cost. We prove matching expected-minimax upper and lower bounds, and hence
$E^\star\asymp\min\{1,1/\Psi+1/\Gamma\}$ above a vanishing technical
floor $\delta_N=O(N^{-3})$: a constructive upper bound
(high-probability in the state channel, in expectation in the response
channel) together with a matching lower bound. This is an expected-minimax
statement: for fixed $K$, the response-noise contribution has order-one
fluctuations and is not claimed to concentrate to an $o(1)$ high-probability
error. In particular, the prediction
error is governed by the \emph{operator norm} of the subspace perturbation (the
task-relevant direction) rather than the Frobenius norm of full reconstruction;
under the frozen scaling $K=O(1)$ this is a geometric, not an asymptotic
factor-$K$, distinction. Simulations are consistent with the additive
two-bottleneck structure and with the necessity argument.
\end{abstract}

\section{Introduction}
\label{sec:intro}

Personalized intervention and recommendation systems routinely face a
\emph{cold-start} bottleneck: a new action (a drug, a treatment, a product) has
no reference-system history (only partial calibration coverage), yet one must
predict its effect on new users from the
outcomes of \emph{other} actions on \emph{other} users. The standard
low-rank model $D=Z\Theta^\top$ captures this through a shared latent state
$Z\in\R^{N\times K}$ and per-arm parameters $\Theta\in\R^{A\times K}$: the
new arm $a^\star$ has a load $\theta_\star$ with no reference-system history
(only partial calibration coverage). We use \emph{intervention} as shorthand
for an arm or action; the theorem concerns outcome prediction under the
randomized observation model below, not causal identification from confounded
observational data.

A common analysis route is to first \emph{recover the latent state}
$Z$ and then \emph{estimate the load} $\theta_\star$. The prediction loss,
however, only probes the \emph{task-relevant direction} of $Z$ (the component
that interacts with $\theta_\star$), rather than a full Frobenius
reconstruction objective. Consequently, prediction and reconstruction expose
\emph{different loss geometry} (directional/operator norm vs.\ Frobenius
norm). The prediction risk has two separate bottlenecks, and neither can be
omitted even though they combine additively in the final bound.

\paragraph{Contributions.}
(i)~We characterize the end-to-end minimax law for cold-start prediction when the
shared representation must itself be inferred from a sparsely observed, noisy
low-rank reference system, while the new arm is separately calibrated and
evaluated on disjoint held-out subjects. Prior transfer and meta-learning
theory already separates representation learning from new-task estimation; our
contribution is the matching, saturated, end-to-end minimax characterization of
the two resulting error sources---state identifiability $\Psi$ and response
estimation $\Gamma$---in this sparse-matrix-history experiment. (ii)~We prove matching expected-minimax upper and lower bounds, yielding
$E^\star\asymp\min\{1,1/\Psi+1/\Gamma\}$ above the vanishing
$O(N^{-3})$ technical floor, with a constructive upper bound that is
high-probability in $\Psi$ and in-expectation in $\Gamma$. (iii)~We show the
prediction error depends on the \emph{operator norm} of the subspace
perturbation (the task-relevant direction) rather than its Frobenius norm, so
prediction exposes a weaker directional norm than the Frobenius loss used for full state reconstruction. (iv)~We
illustrate the additive structure and the necessity
argument numerically.

\section{Related Work}
\label{sec:related}

\paragraph{Shared representations and meta-learning.}
The closest conceptual neighbors study linear shared representations across
tasks. Tripuraneni, Jin, and Jordan \cite{tripuraneni2021provable} analyze
meta-learning of a shared linear representation followed by per-task
adaptation, and their transfer error is itself a sum of a
representation-learning term and a new-task estimation term. Learning with
shared representations, including nearly matching minimax rates and the
connection to transfer and private fine-tuning, is developed in
\cite{niu2024shared}; low-rank column-wise sensing is identified with
multi-task linear representation learning in \cite{singh2025byzantine}. These
results establish representation-learning and transfer guarantees, including
lower bounds, under their respective statistical experiments. Our contribution
is different in kind: we give matching upper and lower bounds for the specific
held-out new-arm prediction loss when the shared state itself is inferred from
a \emph{sparsely observed noisy low-rank matrix}, while the new arm is
separately calibrated and evaluated on disjoint held-out subjects.

\paragraph{Matrix-completion transfer.}
A parallel line transfers a learned low-rank structure from a source matrix to
a target matrix. Jalan et al.\ \cite{jalan2025optimal} study missing
not-at-random matrix completion across low-rank source and target matrices,
establish minimax lower bounds, and match them with an active-sampling method;
their target is entrywise estimation of the target matrix. Representational
transfer for matrix completion \cite{he2024representational} and transfer
learning for matrix completion \cite{liu2025transfer} similarly transfer a
source singular subspace and reduce the problem to low-dimensional regression.
Our setting differs in objective and experiment: we do not estimate a target
matrix but predict the held-out outcomes of a single new arm, from a sparse
reference history plus partial target calibration, without external side
information.

\paragraph{Entry-specific estimation under arbitrary sampling.}
Chen, Xi, and Yu \cite{chen2025entryspecific} study recovery of individual
missing entries under arbitrary observation patterns using network-flow
constructions. For additive matrices, they obtain entry-specific minimax error
characterized by effective resistance; for rank-one matrices, their guarantees
depend on edge-disjoint paths and become minimax-optimal under sufficiently
dense or suitably structured observation patterns. Their framework is directly
relevant to our problem: in the special case $K=1$, the reference matrix and
partially calibrated target column can be viewed as an augmented rank-one
matrix, so held-out target outcomes are missing entries of that augmented
matrix. We therefore do not claim novelty from entry-specific sampling geometry
itself. Our result addresses a regime not covered by these results: fixed general rank
$K$, a sparse random reference matrix combined with a separately calibrated
target column, and a joint held-out prediction loss. In this experiment the
uncertainty decomposes into two statistically distinct channels, subspace
identification from the reference system and target-load estimation from
calibration, yielding the saturated end-to-end law
$\min\{1,\Psi^{-1}+\Gamma^{-1}\}$. Thus the contribution is the general-rank
two-channel minimax characterization, rather than the existence of
graph-dependent difficulty for an individual missing entry.

\paragraph{Rank-one specialization and compatibility.}
The overlap at $K=1$ can be checked explicitly without identifying two
nonidentical parameterizations.  Put
$C_\star^{\rm eff}=C_\star(1-h_0)$.  Setting $K=1$ in our theorem gives
\[
 \Psi=\frac{p\lambda_1^2}{\sigma^2(N+A)},\qquad
 \Gamma=\frac{C_\star^{\rm eff}\theta_\star^2}{\sigma^2},\qquad
 E^\star\asymp\min\{1,\Psi^{-1}+\Gamma^{-1}\}.
\]
The augmented reference-plus-target matrix is then rank one, so it lies in the
model class studied by Chen--Xi--Yu.  Their arbitrary-pattern rank-one result
is expressed through path constructions, while effective resistance is their
sharp characterization for the additive-matrix subclass.  We therefore claim
compatibility of model classes and dense-random-design scaling, not an identity
between effective resistance and $(\Psi,\Gamma)$ or a rederivation of their
entry-specific theorem.  The present theorem instead averages a held-out
prediction loss under a specified random reference/calibration design and
makes the two information channels explicit.

\paragraph{Cold-start recommendation with guarantees.}
Anava et al.\ \cite{anava2015budget} study item cold-start with finite
calibration ratings under a latent-factor model and optimize which users to
query, i.e.\ an optimal-design problem. Barjasteh et al.\ \cite{barjasteh2016cold}
provide provable cold-start guarantees by decoupling warm matrix completion
from transduction, using side information. In contrast, TRIAID does not rely on
user/item attributes and does not optimize the calibration design; it asks for
the fundamental prediction limit under random, constant-fraction calibration coverage
while treating the representation uncertainty itself as part of the minimax
object.

\paragraph{Low-rank estimation tools.}
Matrix completion and low-rank recovery provide the reference point for the
state-estimation channel \cite{keshavan2010matrix,chen2015incoherence}.  For the
noisy regime used in our upper bound we invoke the OptSpace guarantee of
Keshavan, Montanari, and Oh \cite{keshavan2010noisy}, together with sharp
spectral-norm control for random matrices with independent entries
\cite{bandeira2016sharp}.  Subspace perturbation is handled through Wedin's
$\sin\Theta$ theorem \cite{wedin1972perturbation}.  The lower bounds use Fano and
Le Cam type reductions \cite{cover2006elements,tsybakov2009introduction}.
Our target is not full matrix reconstruction: the loss is prediction on a fixed
held-out subject set for a separately calibrated target arm, which changes the
relevant geometry from a full Frobenius reconstruction objective to a
directional prediction objective. Relative to bandit and off-policy work, the
present result is an information-theoretic characterization for a static,
constant-coverage cold-start design rather than a regret or policy-optimization
statement.

\section{Model and Setup}
\label{sec:setup}

We defer the full notation to Appendix~\ref{sec:model} and state the essentials.
Subjects $i\in[N]$, arms $a\in[A]$, latent state $Z\in\R^{N\times K}$ with
$Z^\top Z=I_K$, arm parameters $\Theta\in\R^{A\times K}$, and signal
$D=Z\Theta^\top$ of rank $K$. The reference system $D$ is observed under
Bernoulli$(p)$ with sub-Gaussian noise of variance proxy $\sigma^2$. The
cold-start arm $a^\star$ has load $\theta_\star$ and is calibrated on a
$1-h_0$ fraction of subjects under Bernoulli$(C_\star)$ (effective coverage
$C_\star^{\rm eff}:=C_\star(1-h_0)$). We predict $z_i^\top\theta_\star$ on a holdout set
$\cH$ and measure the clipped normalized loss $\LH=\min\{1,\RH/\Rfull\}$.

Two control quantities govern everything:
\begin{equation}
  \Psi = \frac{p\lambda_K^2}{\sigma^2(N+A)}, \qquad
  \Gamma = \frac{C_\star^{\rm eff}\|\theta_\star\|^2}{K\sigma^2}.
\end{equation}
The frozen regime is $N\asymp A$, $K,\mu,\kappa=O(1)$, $pN\ge\log^3 N$, and
$C_\star=\Theta(1)$ (constant-coverage cold start, not vanishing few-shot).

\section{Main Results}
\label{sec:results}

\begin{theorem}[Minimax, informal]
Fix a holdout $\cH$ and control levels $\psi,\gamma$ for which the
fixed-width shell $\cM(\psi,\gamma)$ is nonempty; let this shell consist of
instances with $\Psi\asymp\psi$, $\Gamma\asymp\gamma$
and admissible holdout $Z_\cH^\top Z_\cH\asymp h_0 I_K$. The expected minimax
risk $E^\star(\psi,\gamma)=\inf_{\hat y}\sup_{P\in\cM(\psi,\gamma)}
\E[\LH]$ satisfies
\begin{align*}
 c\min\{1,\psi^{-1}+\gamma^{-1}\}
 &\le E^\star(\psi,\gamma),\\
 E^\star(\psi,\gamma)
 &\le \min\{1,C(\psi^{-1}+\gamma^{-1})+\delta_N\},
 \qquad \delta_N=O(N^{-3}).
\end{align*}
Consequently $E^\star(\psi,\gamma)\asymp
\min\{1,\psi^{-1}+\gamma^{-1}\}$ whenever
$\psi^{-1}+\gamma^{-1}\ge\delta_N$.
\end{theorem}

\begin{theorem}[Achievability, informal]
The upper bound is constructive. On an event of probability $1-O(N^{-3})$ over
the reference data and target mask (the holdout is fixed), the expected (over target
noise) clipped loss is
$O(1/\Psi+1/\Gamma)$, with a sub-exponential tail in the target noise; the
$1/\Psi$ term concentrates, while the $1/\Gamma$ term is a fixed-$K$ fluctuation
handled in expectation.
\end{theorem}

\paragraph{Probability-level scope.}
The headline law is an expected-minimax law.  The state channel is controlled
with high probability over the reference system, whereas for fixed $K$ the
load-noise term has a nondegenerate sub-exponential distribution and is
controlled in expectation, with an explicit tail bound.  No uniform
high-probability $O(1/\Gamma)$ statement is claimed.

\paragraph{Low-$\Psi$ saturation.}
For $\Psi$ below the fixed spectral threshold, the upper-bound proof uses only
the universal projector bound and hence the clipped loss ceiling; it does not
assert nontrivial spectral recovery in that regime.  Sharpness there comes from
the lower bound, which shows that order-one risk is unavoidable.

The proof (Appendix~\ref{sec:upper}--\ref{sec:tail}) decomposes the prediction
error into a load-estimation term, a direct state term, and a cross term.
The $1/\Psi$ contribution has two sources: the reference-induced load bias
$b$, and the direct directional state error through the operator norm of
$\Delta=\widehat ZR-Z$. The $1/\Gamma$ contribution is the target-noise
variance of the load estimate, controlled by the Fisher information
$C_\star(1-h_0)/\sigma^2$. On the nontrivial upper-bound branch we choose the
safeguard constant so that $d_{\rm id}^2\le 1/2$; the cross term is then
absorbed into the preceding two contributions rather than treated as an
independent rate. A key technical simplification (the ``Key simplification'' remark in Appendix~\ref{sec:perturbation}) is that only the \emph{operator norm} of
the sampled perturbation appears---the $2\!\to\!\infty$ and sampled-bridge
terms are unnecessary for this risk bound, avoiding an
additional logarithmic penalty.

\paragraph{The core conceptual claim.}
Prediction pays only for the task-relevant direction, hence an
\emph{operator-norm} cost, whereas full latent-state reconstruction pays a
\emph{Frobenius-norm} cost. This is a geometric distinction between two
different statistical objectives; under the frozen scaling $K=O(1)$ it is not
claimed as an asymptotic factor-$K$ sample-complexity gap.

\paragraph{A formal comparison.}
Let $\Delta=\widehat ZR-Z$ be the aligned subspace perturbation. The
task-relevant prediction term is the directional cost
$\tfrac1{|\cH|}\norm{\Delta_\cH\thetastar}^2
\le\op{\Delta_\cH}^2\,\norm{\thetastar}^2/|\cH|$, exposing only the operator
norm in the single direction $\thetastar$; a full-state reconstruction metric uses the
Frobenius cost $\norm{\Delta}_F^2=\sum_{k=1}^{K}\norm{\Delta e_k}^2$, which
can be $\Theta(K)$ times the squared operator norm for the same perturbation.
This is a geometric comparison of losses, not a separate minimax lower bound
for reconstruction and not an asymptotic factor-$K$ sample-complexity claim.

\begin{figure}[t]
\centering
\includegraphics[width=0.98\linewidth]{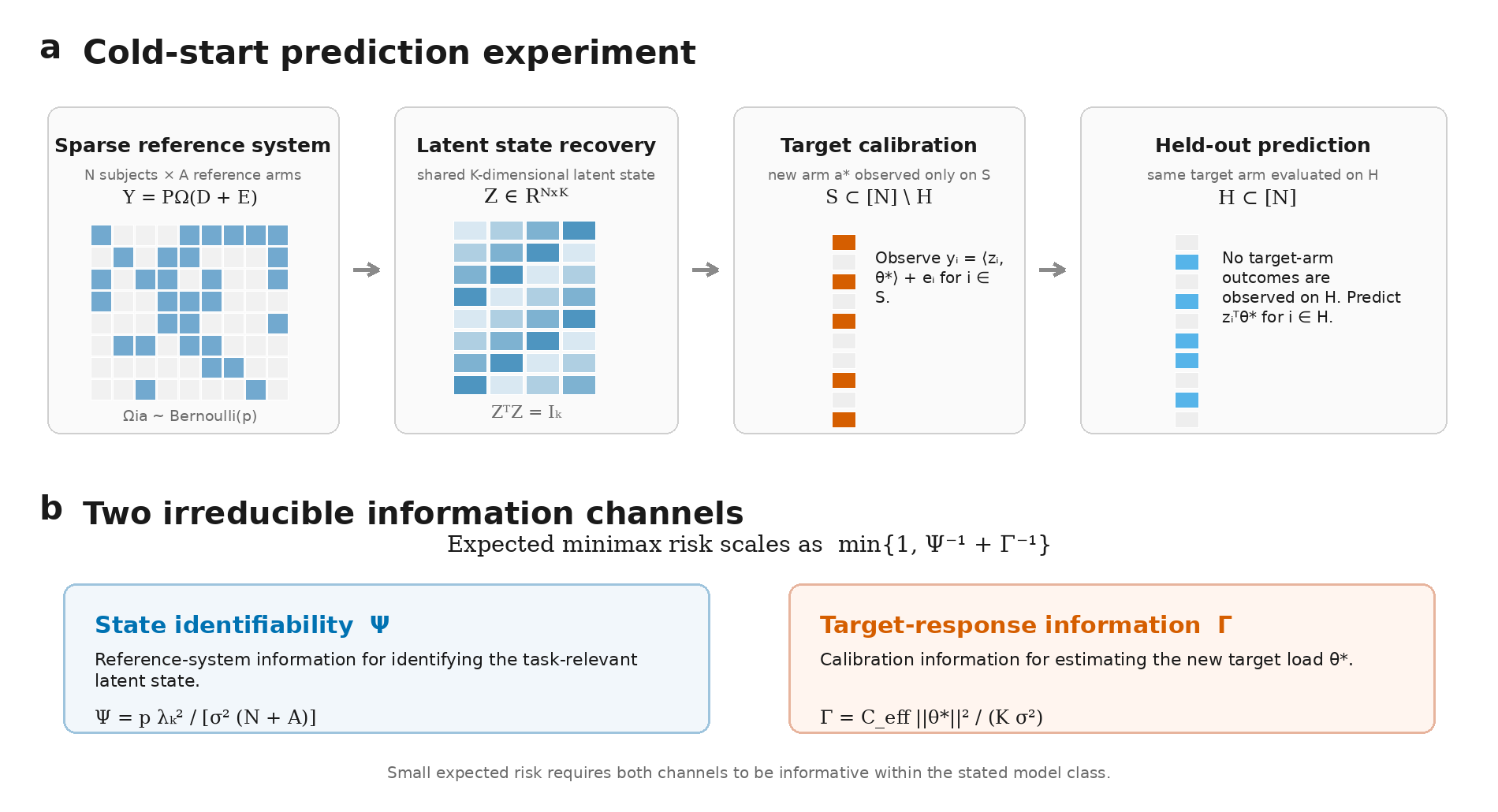}
\caption{Schematic of the cold-start prediction experiment and its two information
channels. Reference outcomes identify a shared latent state $Z$; the new target
load $\theta_\star$ is calibrated only on $S\subset[N]\setminus\cH$, while
prediction is evaluated on the held-out subset $\cH\subset[N]$ with no
observed target-arm outcomes. The state-identifiability control is $\Psi$ and
the target-response-information control is $\Gamma$. This panel is a schematic,
not empirical evidence.}
\label{fig:fig1}
\end{figure}

\begin{figure}[t]
\centering
\includegraphics[width=0.94\linewidth]{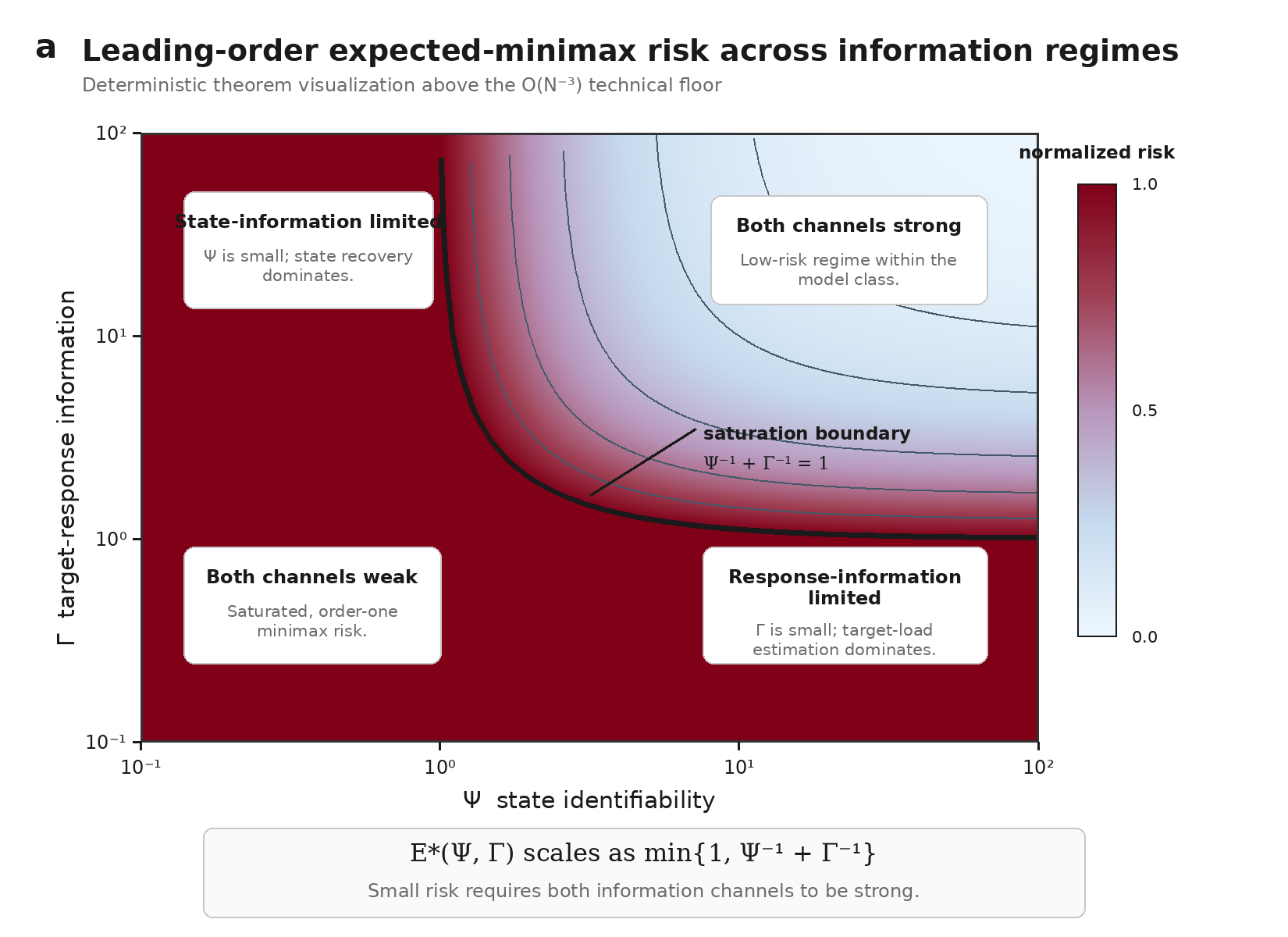}
\caption{Deterministic visualization of the leading-order expected-minimax law
$\min\{1,\psi^{-1}+\gamma^{-1}\}$ above the $O(N^{-3})$ technical floor.
The heavy curve is the saturation boundary $\psi^{-1}+\gamma^{-1}=1$.
Region labels describe which information channel is limiting within the stated
model class; the surface is theorem visualization rather than simulation data.}
\label{fig:fig2}
\end{figure}

\section{Experiments}
\label{sec:experiments}

\begin{figure}[t]
\centering
\includegraphics[width=0.98\linewidth]{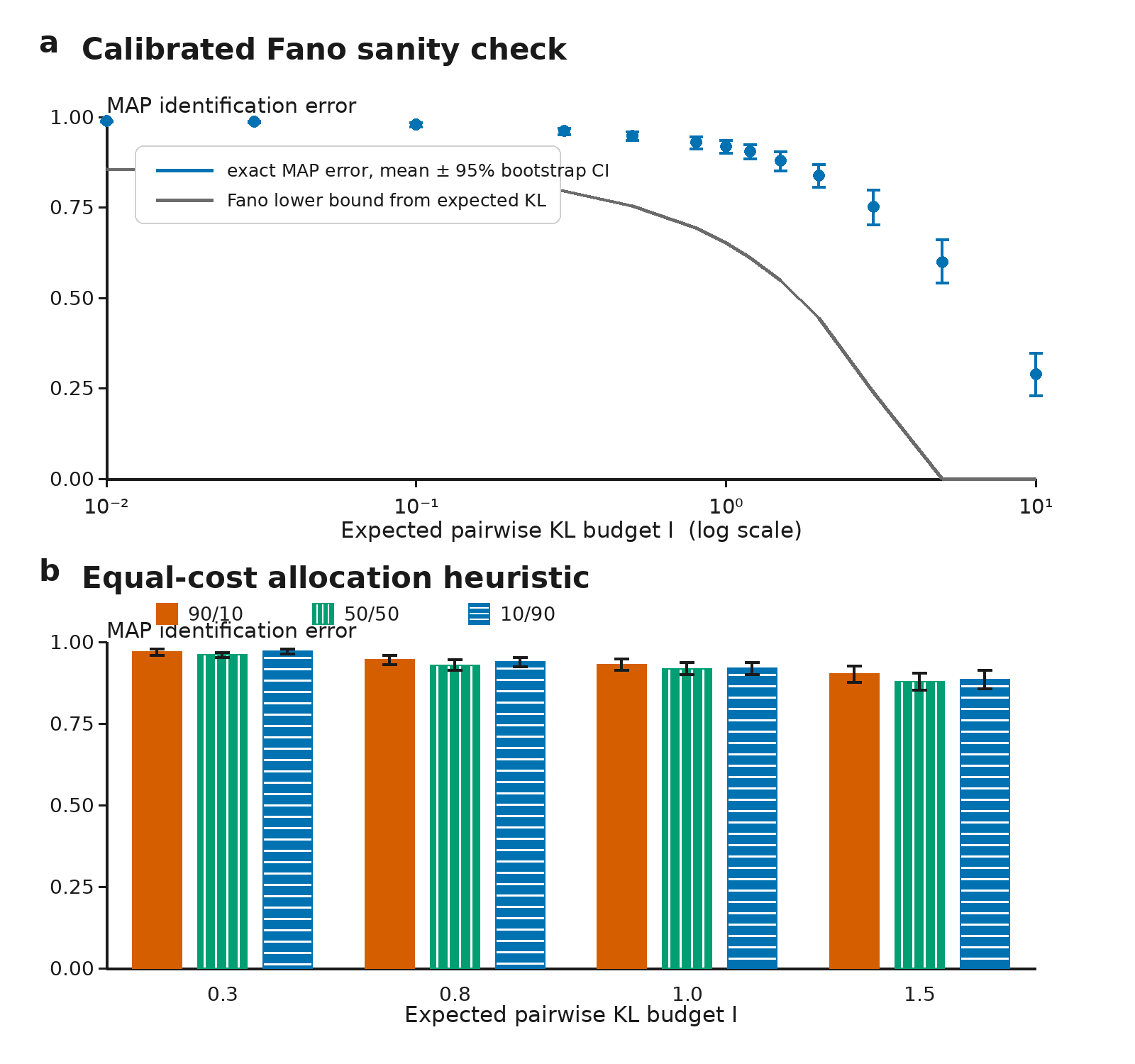}
\caption{Information-theoretic toy diagnostics using the same joint Hadamard
family. (a) Exact MAP identification error with 95\% bootstrap intervals and the
Fano lower bound calibrated to the expected pairwise-KL budget $I$.
(b) Allocation of the same total expected KL budget between reference and target
signals, again with 95\% bootstrap intervals. Neither panel is a one-to-one
numerical witness of the theorem's final lower-bound constructions.}
\label{fig:fig3}
\end{figure}

\begin{figure}[t]
\centering
\includegraphics[width=0.98\linewidth]{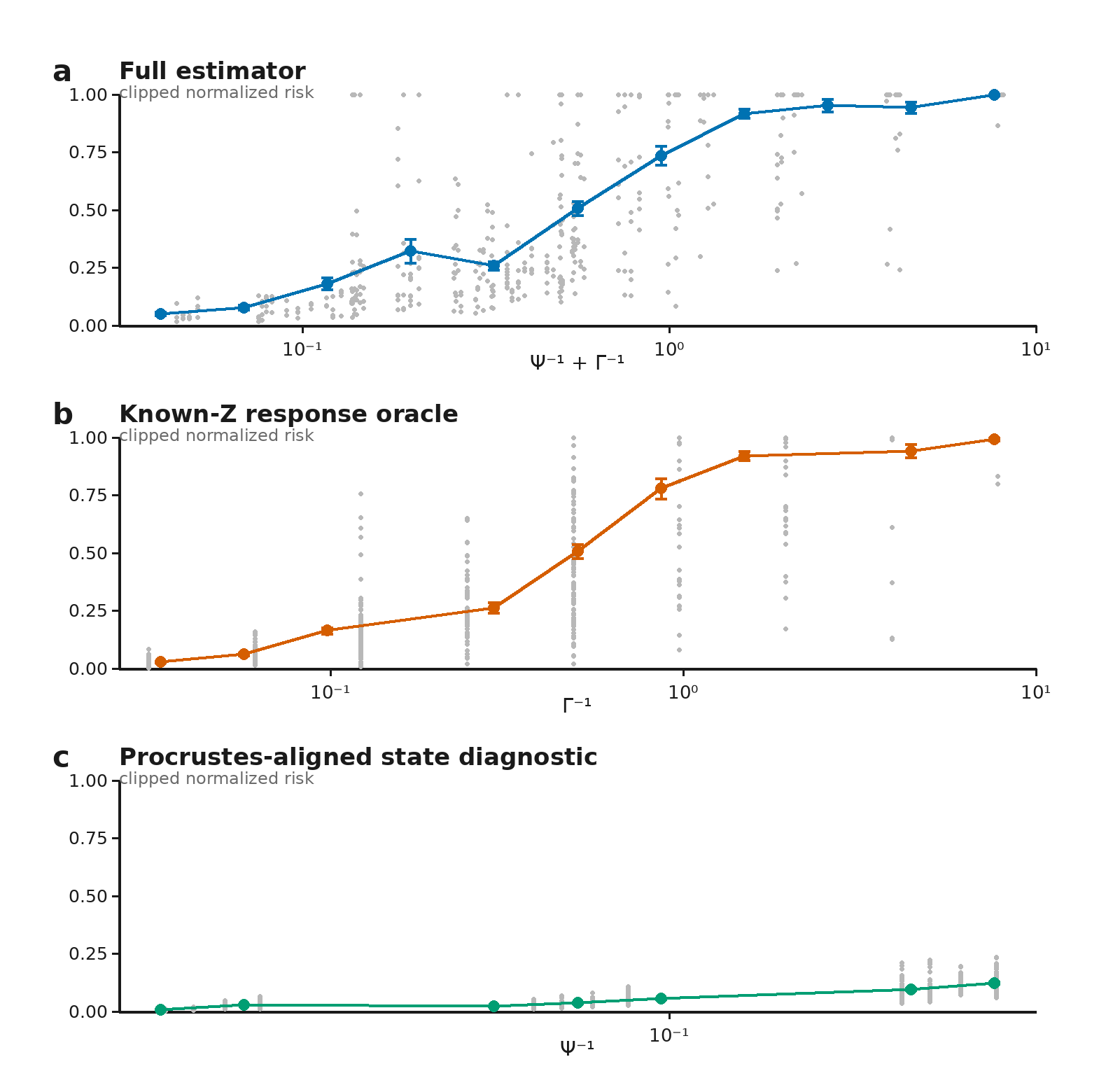}
\caption{Finite-sample diagnostics from the frozen 576-record low-rank sweep.
(a) Full estimator versus $\Psi^{-1}+\Gamma^{-1}$.
(b) Known-$Z$ response oracle versus $\Gamma^{-1}$.
(c) Procrustes-aligned state diagnostic versus $\Psi^{-1}$.
Gray points are frozen simulation records; colored markers are bin means with
$\pm1$ standard error. The different panel coordinates prevent an unsupported
ordering comparison between diagnostics.}
\label{fig:fig4}
\end{figure}

\begin{figure}[t]
\centering
\includegraphics[width=0.90\linewidth]{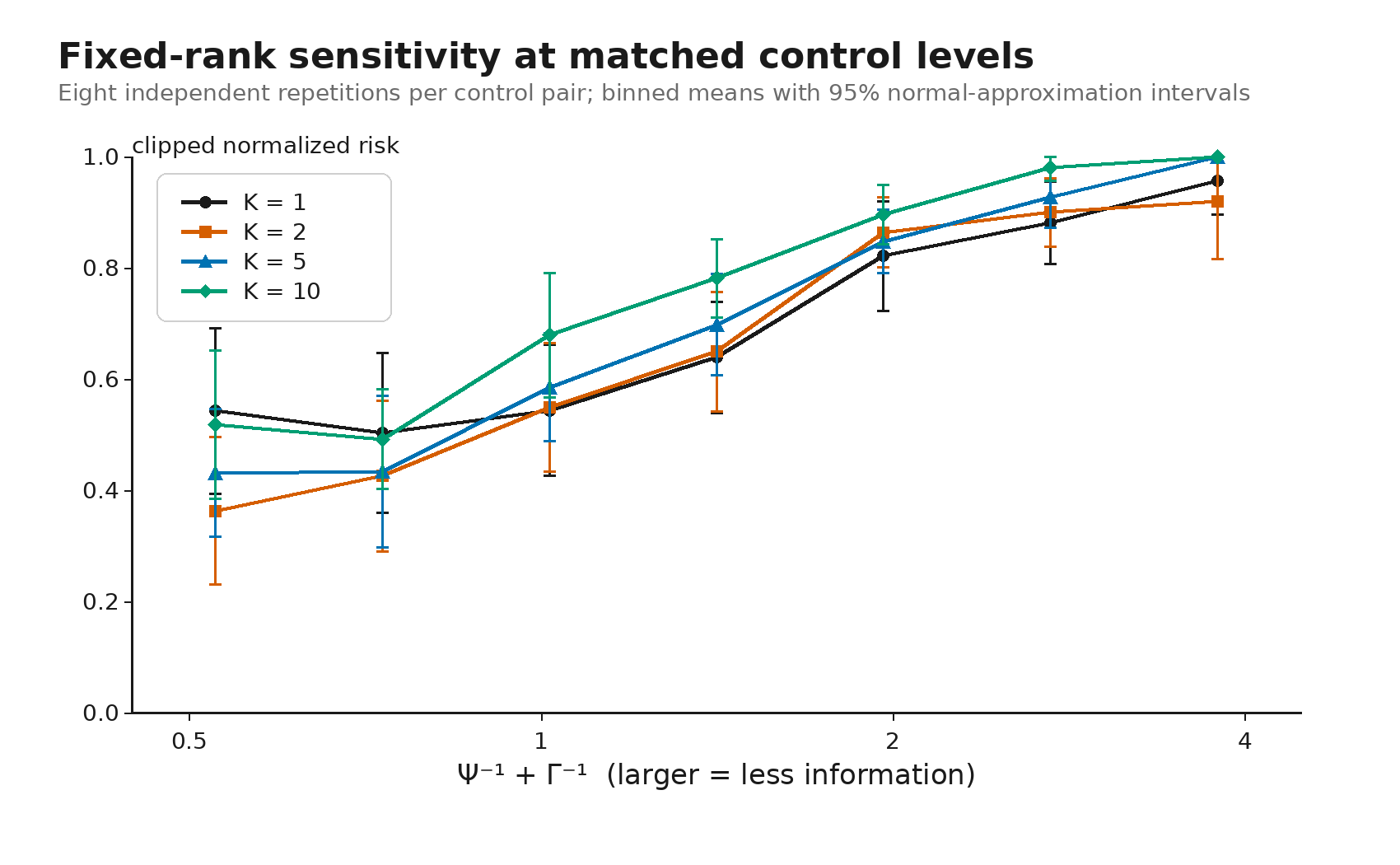}
\caption{Rank-sensitivity diagnostic for $K\in\{1,2,5,10\}$ from the frozen
cross-rank sweep. The experiment holds $(\Psi,\Gamma)$ fixed across ranks by
rescaling $\lambda_K$ and $\|\theta_\star\|$. Each control pair has eight
independent repetitions; markers are binned means and whiskers are 95\%
normal-approximation intervals. Larger $\Psi^{-1}+\Gamma^{-1}$ means less
information. Finite-sample rank dependence remains; no exact monotonicity or
rank-invariant collapse is claimed.}
\label{fig:fig5}
\end{figure}

The numerical section contains diagnostics rather than additional proof and uses
two synthetic constructions. Figure~\ref{fig:fig3} uses a Hadamard
hypothesis-testing toy model with $n=256$, $M=128$ hypotheses, $K=5$
bookkeeping directions, observation rates $q_{\rm ref}=q_\star=0.1$, and
$\sigma=1$. Figures~\ref{fig:fig4}--\ref{fig:fig5} use the low-rank model
$D=Z\Theta^\top$ with $N=256$, $A=128$, and $\sigma=1$. The theorem's
OptSpace sampling condition applies only to the latter family. For
Figure~\ref{fig:fig4} we use $p\in\{0.7,0.8,0.9,1.0\}$, so
$pN\ge179.2>\log^3 256\approx170.5$; Figure~\ref{fig:fig5} uses $p=0.8$.

\paragraph{Information-theoretic toy diagnostics.}
Figure~\ref{fig:fig3}a compares exact MAP identification error with a Fano lower
bound in the Hadamard family. Here the horizontal variable $I$ is the expected
pairwise KL budget: conditional Gaussian KL and averaging over the Bernoulli
masks give, for any two distinct hypotheses,
\[
 \mathbb E\,D_{\rm KL}(P_q\|P_{q'})
 = \frac{q_{\rm ref}\lambda^2+q_\star\alpha^2}{\sigma^2}.
\]
With $q_{\rm ref}=q_\star=0.1$ and $\lambda^2=\alpha^2=5I$, this equals $I$.
The standard average-pairwise-KL upper bound on mutual information therefore
yields the displayed Fano curve $1-(I+\log 2)/\log M$, clipped at zero. This
family is not the final state-side hard family used in
Appendix~\ref{sec:state-fano}, where the non-holdout target calibration law is
fixed across hypotheses. Panel a is therefore a calibrated Fano sanity check,
not a one-to-one numerical witness of the $1/\Psi$ lower bound.

Figure~\ref{fig:fig3}b keeps the same expected pairwise-KL budget $I$ but splits
it between reference and target channels: $\lambda^2=10rI$ and
$\alpha^2=10(1-r)I$, so the two expected KL contributions are $rI$ and
$(1-r)I$. The balanced split has the lowest mean error at all four displayed
budgets, but the differences are small relative to the bootstrap uncertainty
intervals. This is an equal-cost heuristic in the same joint toy family, not
evidence for the theorem's additive decomposition.

\paragraph{Finite-sample scaling diagnostic.}
Figure~\ref{fig:fig4} uses a rank-$K$ truncated-SVD state initialization
followed by least-squares calibration and held-out prediction across a sweep of
$p\in\{0.7,0.8,0.9,1.0\}$, $\lambda_K$, $C_\star$, and
$\|\theta_\star\|$. Thus its reference sampling levels satisfy the explicit
sufficient condition $pN\ge\log^3N$. This is an untrimmed $Y/p$ spectral
initialization diagnostic, not a literal implementation of the full
trimmed-and-refined OptSpace construction.

The three panels deliberately use different horizontal coordinates. Panel a
plots full-estimator risk against $\Psi^{-1}+\Gamma^{-1}$. Panel b plots the
known-$Z$ response oracle against $\Gamma^{-1}$. Panel c plots the
Procrustes-aligned state diagnostic against $\Psi^{-1}$. Gray points are all 576
frozen records, while colored markers are log-bin means with $\pm1$ standard
error. The full-estimator binned trend is approximately monotone and saturates
near one, although the raw points do not lie on a single curve. Because the
state diagnostic uses ground-truth $Z$ for gauge alignment, it is diagnostic
rather than implementable. No cross-panel ordering is asserted.

\paragraph{Fixed-rank sensitivity.}
Figure~\ref{fig:fig5} repeats a control-matched sweep for
$K\in\{1,2,5,10\}$ at $p=0.8$, rescaling $\lambda_K$ and
$\|\theta_\star\|$ so that $(\Psi,\Gamma)$ are held fixed. Each of the 25
control pairs is repeated eight times. The displayed curves are binned means
with 95\% normal-approximation intervals. As
$\Psi^{-1}+\Gamma^{-1}$ increases, information decreases and risk generally
increases. A visible finite-sample rank-dependent shift remains. The figure
does not claim exact monotonicity or rank-invariant collapse.

\begin{table}[h]
\centering
\small
\begin{tabularx}{\linewidth}{@{}p{0.28\linewidth}Xp{0.14\linewidth}@{}}
\toprule
\textbf{Object} & \textbf{Role} & \textbf{Figure} \\
\midrule
cold-start model and two controls & exact schematic of the stated experiment & Fig.~\ref{fig:fig1} \\
minimax law $\min\{1,\psi^{-1}+\gamma^{-1}\}$ & deterministic theorem visualization & Fig.~\ref{fig:fig2} \\
generic Fano and allocation checks & joint-family Hadamard diagnostics & Fig.~\ref{fig:fig3} \\
finite-sample scaling & frozen spectral-initialization + LS diagnostics & Fig.~\ref{fig:fig4} \\
fixed-rank sensitivity & frozen $K\in\{1,2,5,10\}$ control-matched sweep & Fig.~\ref{fig:fig5} \\
\bottomrule
\end{tabularx}
\caption{Figure-evidence mapping. Figure~\ref{fig:fig1} is a schematic and
Figure~\ref{fig:fig2} is deterministic theorem visualization;
Figures~\ref{fig:fig3}--\ref{fig:fig5} are numerical diagnostics, not
components of the proof.}
\label{tab:mapping}
\end{table}

\clearpage
\section{Discussion}
\label{sec:discussion}

Within the model class studied here, both bottlenecks are necessary: state
identifiability $\Psi$ and response estimation $\Gamma$ enter separately, and
small risk requires both $\Psi^{-1}$ and $\Gamma^{-1}$ to be small. The final
risk combines them additively, but neither term can be omitted. A design heuristic---formal only under an explicit
resource-allocation model (equal unit costs and a fixed total budget)---is to
\emph{balance} information budget across the state and response channels in
the constant-calibration cold-start regime; the present theorem does not itself define
such an allocation problem. Extending the theory
to vanishing $C_\star\to0$ and to adaptive/sequential designs is left to
future work.

\appendix

\section{Notation and Model}
\label{sec:model}

\paragraph{Data-generating process.}
There are $N$ subjects indexed by $i \in [N]$ and $A$ arms (interventions)
indexed by $a \in [A]$. Each arm $a$ carries an unknown parameter
$\theta_a \in \R^K$, and the subjects share a latent state matrix
$Z \in \R^{N \times K}$ with orthonormal columns:
\begin{equation}
  Z^\top Z = I_K .
\end{equation}
The signal matrix is
\begin{equation}
  D = Z \Theta^\top \in \R^{N\times A}, \qquad
  \Theta = (\theta_1, \dots, \theta_A)^\top \in \R^{A\times K},
  \qquad \rank(D) = K .
\end{equation}
Since $Z^\top Z = I_K$, the nonzero singular values of $D$ coincide with those
of $\Theta$; we denote them $\sigma_1 \ge \dots \ge \sigma_K = \lambdaK > 0$,
and write $\kappa = \sigma_1 / \lambdaK$ for the condition number and $\mu$ for
the (standard two-sided) incoherence parameter of $D=Z\Theta^\top$ (i.e., of
both the left and right singular subspaces $Z$ and $\Theta$).

\paragraph{Reference system (in-sample observations).}
Entries of $D$ are observed through an independent mask
$\Omega_{ia} \sim \mathrm{Bern}(p)$:
\begin{equation}
  Y_{ia} = D_{ia} + E_{ia} \quad\text{if } \Omega_{ia}=1,
\end{equation}
where $\{E_{ia}\}$ are independent zero-mean sub-Gaussian random variables
with variance proxy $\sigma^2$. Write
$\cP_\Omega(M)$ for the entrywise projection onto the observed set $\Omega$.

\paragraph{Cold-start target arm and holdout split.}
The goal is a \emph{new} arm $a^\star$ with load $\thetastar\in\R^K$ that is not
one of the reference arms. Fix a holdout fraction $\hzero\in(0,1)$ (a fixed
constant) and a holdout set $\cH\subset[N]$ of size $|\cH|=\hzero N$. We
assume $\cH$ is \emph{admissible}:
$\op{Z_\cH^\top Z_\cH-\hzero I_K}\le\rho\min\{\hzero,1-\hzero\}$ for a constant
$\rho<1/4$ (a uniform random $\cH$ satisfies this with probability
$1-O(N^{-3})$ by Corollary~\ref{cor:holdout}). The target arm is calibrated only on the
complement $[N]\setminus\cH$: for each
$i\notin\cH$ we observe, independently,
\begin{equation}
  y_i = \langle z_i, \thetastar\rangle + e_i \quad\text{if } \omega_i=1,
  \qquad \omega_i \sim \mathrm{Bern}(\Cstar),
\end{equation}
where $z_i^\top$ denotes the $i$-th row of $Z$ and $\{e_i\}$ are independent
zero-mean sub-Gaussian errors with variance proxy $\sigma^2$. The observed
target set is $S=\{i\notin\cH:\omega_i=1\}$. This design makes $\cH$ disjoint
from $S$ by construction and independent of the target mask. Let
$\Ceff=\Cstar(1-\hzero)$ denote the \emph{effective} calibration coverage; then
$|S|=\Ceff\,N(1+o(1))$.

\paragraph{Prediction target and clipped loss.}
A predictor $\hat y: \cH \to \R$ has (unclipped) risk
\begin{equation}
  \RH(\hat y) = \frac{1}{|\cH|}\sum_{i\in\cH}\bigl(\hat y_i
    - \langle z_i, \thetastar\rangle\bigr)^2,
  \qquad
  \Rfull = \frac{1}{|\cH|}\sum_{i\in\cH}\langle z_i,\thetastar\rangle^2 ,
\end{equation}
and we measure the \emph{clipped normalized loss}
\begin{equation}
  \LH(\hat y) \;=\; \min\Bigl\{1,\ \frac{\RH(\hat y)}{\Rfull}\Bigr\}
  \;\in\;[0,1],
\end{equation}
equivalently the clipped advantage $[\AH]_+=\max\{0,1-\RH/\Rfull\}=1-\LH$. The
trivial predictor $\hat y\equiv0$ attains $\LH=1$. All statements below are
about $\LH$; the fallback predictor in the upper bound realizes the clipping.

\paragraph{Frozen regime (all results below).}
\begin{align}
  N &\asymp A, & K,\mu,\kappa &= O(1), & pN &\ge \log^3 N,\nonumber\\
  \Cstar&=\Theta(1), & \hzero&\in(0,1)\ \text{fixed}. &&
\end{align}
The condition $\Cstar=\Theta(1)$ defines the \emph{constant-calibration cold-start}
regime: the target arm has a constant calibration fraction and is not
vanishingly few-shot. The regime $\Cstar \to 0$ is out of scope.  Throughout,
constants may depend on the fixed envelopes implicit in $N\asymp A$,
$K,\mu,\kappa=O(1)$ and on the fixed values/bounds for $\Cstar,\hzero,\rho$, but
not on $N,\psi,$ or $\gamma$.

\paragraph{Two control quantities.}
\begin{align}
  \PsiQ &= \frac{p\,\lambdaK^2}{\sigma^2\,(N+A)}
  &&\text{(state identifiability)},\nonumber\\
  \GammaQ &= \frac{\Ceff\,\norm{\thetastar}^2}{K\,\sigma^2}
  &&\text{(response estimation)}.
\end{align}
Note that $\GammaQ$ uses the \emph{effective target} coverage
$\Ceff$ (the Fisher information of the load estimate is
$\Ceff/\sigma^2$), not the reference coverage $p$; since $\hzero$
is a fixed constant, this distinction does not alter the asymptotic minimax scaling.

\section{Main Results}
\label{sec:main-thm}

\paragraph{Minimax shell.}
The quantities $\PsiQ,\GammaQ$ vary with the instance, so a well-posed minimax
statement must fix them before the $\inf/\sup$. The holdout $\cH$ is
\emph{fixed} (not part of the random experiment) throughout. Fix once and for
all shell constants $0<c_{\rm sh}<1<C_{\rm sh}<\infty$. For control levels
$\psi,\gamma>0$ define
\begin{equation}
  \cM(\psi,\gamma)
  = \Bigl\{\text{frozen-regime instances: }
      c_{\rm sh}\psi\le\PsiQ\le C_{\rm sh}\psi,\quad
      c_{\rm sh}\gamma\le\GammaQ\le C_{\rm sh}\gamma\Bigr\}.
\end{equation}
This fixed-width definition is what the shorthand $\PsiQ\asymp\psi$,
$\GammaQ\asymp\gamma$ means below. Define the expected minimax risk
\begin{equation}
  \E^*(\psi,\gamma)
  \;=\; \inf_{\hat y}\sup_{P\in\cM(\psi,\gamma)}
        \E_{P}\Bigl[\LH(\hat y)\Bigr].
  \label{eq:minimax}
\end{equation}

\begin{theorem}[Expected minimax, headline]\label{thm:minimax}
For all control levels $\psi,\gamma>0$ for which $\cM(\psi,\gamma)$ is
nonempty, there are constants $C\ge c>0$, uniform over the frozen regime and
shell, such that
\begin{equation}
  \E^*(\psi,\gamma)
  \;\le\; \min\Bigl\{1,\ C\bigl(\psi^{-1}+\gamma^{-1}\bigr)+\delta_N\Bigr\},
  \qquad \delta_N = O(N^{-3}),
\end{equation}
and
\begin{equation}
  \E^*(\psi,\gamma)
  \;\ge\; c\,\min\Bigl\{1,\ \psi^{-1}+\gamma^{-1}\Bigr\}.
\end{equation}
Hence on the statistically relevant region $\psi^{-1}+\gamma^{-1}\ge\delta_N$,
\begin{equation}
  \E^*(\psi,\gamma) \;\asymp\; \min\Bigl\{1,\ \psi^{-1}+\gamma^{-1}\Bigr\}.
\end{equation}
\end{theorem}

\begin{corollary}[Rank-one specialization]\label{cor:rankone}
When $K=1$, the control quantities reduce exactly to
\[
 \Psi=\frac{p\lambda_1^2}{\sigma^2(N+A)},\qquad
 \Gamma=\frac{C_\star^{\rm eff}\theta_\star^2}{\sigma^2},
\]
and Theorem~\ref{thm:minimax} becomes
$E^\star(\psi,\gamma)\asymp\min\{1,\psi^{-1}+\gamma^{-1}\}$ above the same
technical floor.  This is an algebraic specialization of our random-design
held-out prediction theorem.  It does not identify $(\Psi,\Gamma)$ with the
sampling-graph quantities used by arbitrary-pattern entry-specific estimators.
\end{corollary}

The upper bound is constructive. Its precise form keeps the two probability
layers separate:

\begin{proposition}[Constructive achievability, two layers]\label{prop:achieve}
There is an estimator $\hat y$ with an observable fallback such that, on an
event $\cE$ of probability $1-O(N^{-3})$ over the reference observations and
the target mask (both independent of the target \emph{outcome} noise), the
following hold. The holdout $\cH$ is fixed and admissible.
\begin{enumerate}
  \item[(i)] (expectation over target noise)
  $\E_e\Bigl[\LH(\hat y)\,\Big|\,\cE\Bigr]
   \le C\bigl(\PsiQ^{-1}+\GammaQ^{-1}\bigr)$, where $\E_e$ averages only over
  the target noise $\{e_i\}$;
  \item[(ii)] (sub-exponential tail in target noise) for every $t\ge0$,
  $\PP_e\Bigl(\LH(\hat y)
   \ge C\bigl(\PsiQ^{-1}+(1+t)\,\GammaQ^{-1}\bigr)\,\Big|\,\cE\Bigr)
   \le 2\exp\{-c\min(t^2,t)\}$.
\end{enumerate}
Integrating the tail and adding the $O(N^{-3})$ mass of the complement of
$\cE$ (since the clipped loss lies in $[0,1]$) yields
$\E\bigl[\LH(\hat y)\bigr]
 \le C(\PsiQ^{-1}+\GammaQ^{-1})+\delta_N$ with $\delta_N=O(N^{-3})$.
\end{proposition}

\begin{remark}[Why the load noise does not concentrate]\label{rem:noconc}
With $K=O(1)$ fixed and $Z^\top Z=I_K$, the load estimate has Fisher
information of constant order $\Ceff/\sigma^2$; its noise term is a fixed-$K$
sub-exponential random variable with $\Theta(1)$ fluctuations, not a quantity
that concentrates at rate $o(1)$ as $N\to\infty$. This is why the
$\GammaQ^{-1}$ term appears in \emph{expectation} (and as a sub-exponential
tail) rather than in a $1-o(1)$ high-probability statement, whereas the
$\PsiQ^{-1}$ term (spectral estimate over an $N\times A$ matrix) genuinely
concentrates at $1-o(1)$.
\end{remark}

\section{Upper Bound}
\label{sec:upper}

We prove Proposition~\ref{prop:achieve}. All ``with high probability''
statements below are over the reference observations and the target mask; the
holdout $\cH$ is fixed and admissible.

\subsection{Step 1: Spectral subspace recovery}
\label{sec:spectral}

\begin{lemma}[Spectral bound]\label{lem:spectral}
Under the frozen regime there exist $\Zhat\in\R^{N\times K}$ with
$\Zhat^\top\Zhat=I_K$ and an orthogonal matrix $R\in O(K)$ such that, with
probability $1-O(N^{-3})$ over the reference observations,
\begin{equation}
  \dId^2 \;:=\; \op{\Zhat\Zhat^\top - Z Z^\top}^2
  \;\le\; \frac{C_{\mathrm{spec}}}{\PsiQ}.
  \label{eq:spectral}
\end{equation}
for a constant $C_{\mathrm{spec}}$ uniform over the fixed frozen-regime envelopes.
\end{lemma}

\begin{proof}[Proof of Lemma~\ref{lem:spectral}]
Fix a sufficiently large absolute threshold $\Psi_0$, chosen below. We run the
trimmed OptSpace estimator of \cite{keshavan2010noisy} for \emph{all}
instances, and let $\Zhat$ be its top-$K$ left singular vectors; the split
below only selects which inequality bounds $\dId^2$, and the estimator itself
never depends on $\Psi$.

\emph{Trivial regime} $\PsiQ\le\Psi_0$. We use only the universal projector
bound $\dId^2=\op{\Zhat\Zhat^\top-ZZ^\top}^2\le1$ for any orthonormal $\Zhat$
(both are rank-$K$ projectors); no OptSpace accuracy guarantee is required here.
This gives $\dId^2\le1\le\Psi_0/\PsiQ$, so $C_{\mathrm{spec}}\ge\Psi_0$.
This part of the upper bound is deliberately saturated: it certifies no
nontrivial spectral recovery when $\PsiQ\le\Psi_0$.  The order-one minimax
behavior in this low-information region is supplied by the state-side lower
bound in Section~\ref{sec:state-fano}, not by a sharper achievability estimate.

\emph{Nontrivial regime} $\PsiQ>\Psi_0$. Write $m=\max\{N,A\}$, $n=\min\{N,A\}$ and
$\alpha=m/n=\Theta(1)$; transposing the matrix if necessary does not change the
problem. Conditional on $|\Omega|=M$, a Bernoulli$(p)$ mask is exactly a
uniformly random $M$-entry subset, and $M=pNA(1+o(1))$ with exponentially
small failure probability. The sample-size hypothesis in Theorem~1.2 of
\cite{keshavan2010noisy} is $M\ge C n\sqrt\alpha\,\kappa^2$ times a maximum of
terms that are $O(\log n)$ when $K,\mu,\kappa,\alpha=O(1)$; it is therefore
implied by $pN\ge\log^3N$ for all large $N$.

In the notation of that theorem,
\begin{equation}
  \frac{1}{\sqrt{mn}}\norm{\widehat M-D}_F
  \;\le\; C\kappa^2\frac{n\sqrt{K\alpha}}{M}\,\op{\widetilde E_\Omega},
\end{equation}
provided the right-hand side is below the smallest singular value. Since
$M\asymp p mn$ and $m/n=\Theta(1)$, multiplying by $\sqrt{mn}$ gives
\begin{equation}
  \op{\widehat M-D}\le\norm{\widehat M-D}_F
  \;\lesssim\;\frac{\op{\widetilde E_\Omega}}{p}.
\end{equation}
Here $\widetilde E_\Omega$ is the trimmed observed-noise matrix. Keshavan et
al.\ note that once the sample size is at least a constant multiple of
$n\log n$, no row or column is over-represented with high probability; on that
event trimming is inactive and $\widetilde E_\Omega=E_\Omega$. Our stronger
assumption $pN\ge\log^3N$ places us in this regime.

\emph{Noise operator norm.} $E_\Omega$ has independent, centered, sub-Gaussian
entries of variance proxy $\sigma^2$ on the observed set. To make the
Bandeira--van Handel invocation precise, truncate each noise at
$T=C\sigma\sqrt{\log(NA)}$ and recenter; the discarded event has probability
$O(N^{-4})$ for $C$ large, and the recentering bias is polynomially small,
$O((NA)^{-c})$, with $c$ chosen large enough to be absorbed by the
$O(N^{-3})$ failure budget. The retained matrix has row/column variance
scale $O(\sigma^2 p(N+A))$ and max-entry scale $O(\sigma\sqrt{\log(NA)})$.
Apply Corollary~3.12 of Bandeira--van Handel
\cite{bandeira2016sharp} to the self-adjoint dilation of this rectangular
matrix; Remark~3.13 supplies the corresponding tail-probability form. Taking
the tail parameter of order $\log N$ therefore gives, with probability
$1-O(N^{-3})$,
\begin{equation}
  \op{E_\Omega}
  \;\lesssim\;
  \sigma\sqrt{p(N+A)}
  +\sigma\log(NA).
\end{equation}
Under $pN\ge\log^3N$ and $N\asymp A$, the second term is lower order, so
\begin{equation}
  \op{E_\Omega}
  \;\lesssim\; \sigma\sqrt{p(N+A)} .
\end{equation}
Consequently
\begin{equation}
  \op{\widehat M-D}
  \;\lesssim\;\sigma\sqrt{\frac{N+A}{p}},
\end{equation}
and hence
\[
  \frac{\op{\widehat M-D}}{\lambdaK}\lesssim\PsiQ^{-1/2}.
\]
Choosing $\Psi_0$ large enough makes this ratio at most $1/2$.  The
small-error condition of Theorem~1.2 then holds, and Wedin's $\sin\Theta$
theorem \cite{wedin1972perturbation} gives $\dId^2\lesssim1/\PsiQ$.

For OptSpace's incoherence conditions, $\mu_0=O(\mu)=O(1)$. In Keshavan's
normalization $U^\top U=mI$, $V^\top V=nI$, condition A2 follows from
\begin{equation}
  \Bigl|\sum_k U_{ik}(\sigma_k/\sigma_1)V_{jk}\Bigr|
  \;\le\;\norm{U_i}\norm{V_j}\;\le\;\mu_0K,
\end{equation}
so one may take $\mu_1=O(\mu_0\sqrt K)=O(1)$ for fixed $K$.
\end{proof}

\subsection{Step 2: Procrustes perturbation and the trivial submatrix bound}
\label{sec:perturbation}

With $R$ as in Lemma~\ref{lem:spectral}, define the aligned perturbation
\begin{equation}
  \Delta \;=\; \Zhat R - Z \;\in\;\R^{N\times K},
\end{equation}
whose rows are $\delta_i^\top = (R^\top \hat z_i - z_i)^\top$. Let
$\theta_{\max}$ denote the largest principal angle between the column spaces of
$\Zhat$ and $Z$. With the optimal $R$,
$\op{\Zhat R-Z}=2\sin(\theta_{\max}/2)$, while the projector distance is
$\dId=\sin\theta_{\max}$; since $\theta_{\max}\le\pi/2$,
$2\sin(\theta/2)\le\sqrt2\sin\theta$. Hence
\begin{equation}
  \op{\Delta} \;\le\; \sqrt{2}\,\dId ,
\end{equation}
so $C_{\mathrm{proc}}=\sqrt2$.

\begin{lemma}[Trivial submatrix bound]\label{lem:submatrix}
Let $S\subset[N]$ be any subset and $\Delta_S$ the $|S|\times K$ submatrix of
$\Delta$ with rows in $S$. Then
\begin{equation}
  \op{\Delta_S} \;\le\; \op{\Delta} \;\le\; C_{\mathrm{proc}}\,\dId .
\end{equation}
\end{lemma}

\begin{remark}[Key simplification]\label{rem:key}
A $2\!\to\!\infty$ bound, a sampled-perturbation bridge, and a $\rho_D$
term are unnecessary here: because the load-estimation operator norm
$\op{\Ghat^{-1}\Zhat_S^\top} = O(1/\sqrt{\Ceff})$ only exposes the
\emph{operator norm} of $\Delta_S$ (not any row-wise norm), the trivial
inequality $\op{\Delta_S}\le\op{\Delta}$ suffices. See
Eq.~\eqref{eq:load-decomp} below.
\end{remark}

\subsection{Step 3: Load estimation (the LS bridge, two layers)}
\label{sec:load}

Let $S=\{i\notin\cH : \omega_i=1\}$ be the observed target set, with
$m=|S|=\Ceff N(1+o(1))$, and let $Z_S,\Zhat_S\in\R^{m\times K}$ be the
corresponding rows, $y_S\in\R^m$ the responses. Define
\begin{equation}
  \Ghat = \Zhat_S^\top \Zhat_S .
\end{equation}
The estimator is least squares with an observable safeguard:
\begin{equation}
  \thetahat_\star =
  \begin{cases}
    \Ghat^{-1}\Zhat_S^\top y_S, & \Ghat \succeq \tfrac{\Ceff}{2} I_K,\\[2pt]
    0, & \text{otherwise}.
  \end{cases}
\end{equation}
Since $\Ghat$ is observable, the fallback event is observable.

\begin{lemma}[Safeguard success]\label{lem:safeguard}
There is a constant $c_{\mathrm{sg}}>0$, uniform over the fixed frozen-regime envelopes, such that, if
$\PsiQ\ge c_{\mathrm{sg}}^{-1}$, then with probability $1-O(N^{-3})$ over the
reference data and the target mask, the safeguard event
$\Ghat\succeq\tfrac{\Ceff}{2}I_K$ holds.
\end{lemma}

\begin{proof}[Proof of Lemma~\ref{lem:safeguard}]
Conditional on $\cH$, each row of $[N]\setminus\cH$ is observed independently
with probability $\Cstar$, so
$\E_\omega[Z_S^\top Z_S]=\Cstar\,Z_{[N]\setminus\cH}^\top Z_{[N]\setminus\cH}
\succeq\Cstar(1-\rho)(1-\hzero)I_K=(1-\rho)\Ceff I_K$ by the quantitative
admissibility ($\rho<1/4$). To make the concentration explicit, fix a unit vector $u\in\R^K$ and write
$X_i=(\omega_i-\Cstar)(u^\top z_i)^2$ over $i\notin\cH$. Incoherence gives
$|X_i|\le\mu K/N$, while
$\sum_i\operatorname{Var}(X_i)\le C/N$ because
$\sum_i(u^\top z_i)^2\le1$. Scalar Bernstein therefore yields
$\PP(|\sum_iX_i|>\eta)\le2e^{-c\eta^2N}$ for every fixed constant $\eta>0$.
A fixed $1/4$-net of $S^{K-1}$ has at most $9^K=O(1)$ points, and the standard
net-to-operator argument converts these scalar bounds into
\begin{equation}
 \op{Z_S^\top Z_S-\E_\omega Z_S^\top Z_S}\le\eta
\end{equation}
with probability $1-e^{-cN}$. Since $\rho<1/4$ is fixed, choose
$\eta<[(1-\rho)-3/4]\Ceff$. Then, in particular, with probability
$1-O(N^{-3})$,
\begin{equation}
  Z_S^\top Z_S\;\succeq\;\tfrac{3}{4}\Ceff I_K .
\end{equation}
Substituting $\Zhat_S R=Z_S+\Delta_S$ (equivalently
$\Zhat_S=(Z_S+\Delta_S)R^\top$),
\begin{equation}
  \Ghat=\Zhat_S^\top\Zhat_S
  =R\bigl(Z_S^\top Z_S+Z_S^\top\Delta_S+\Delta_S^\top Z_S
       +\Delta_S^\top\Delta_S\bigr)R^\top .
\end{equation}
The perturbation terms satisfy
\[
  2\op{Z_S}\op{\Delta_S}+\op{\Delta_S}^2
  \le C\sqrt{\Ceff}\,\op{\Delta_S}+\op{\Delta_S}^2.
\]
By Lemma~\ref{lem:submatrix},
$\op{\Delta_S}\le C_{\mathrm{proc}}\dId$. By the spectral bound
(Lemma~\ref{lem:spectral}), $\dId^2\le C_{\mathrm{spec}}/\PsiQ\le
C_{\mathrm{spec}}c_{\mathrm{sg}}$; taking $c_{\mathrm{sg}}$ below a sufficiently small
regime-uniform constant makes the perturbation $\le\Ceff/4$, hence
$\Ghat\succeq\tfrac{\Ceff}{2}I_K$. This uses only the trivial submatrix bound,
not any $2\!\to\!\infty$ bound.
\end{proof}

\begin{lemma}[LS bridge]\label{lem:ls}
On the safeguard event $\Ghat\succeq\tfrac{\Ceff}{2}I_K$, write the aligned
load error as
\begin{equation}
  R^\top\thetahat_\star - \thetastar
  \;=\; -b + x,
  \qquad
  b = R^\top\Ghat^{-1}\Zhat_S^\top \Delta_S\,\thetastar,
  \qquad
  x = R^\top\Ghat^{-1}\Zhat_S^\top e_S .
  \label{eq:load-decomp}
\end{equation}
Then:
\begin{enumerate}
  \item[(i)] (design bias) $\norm{b}
  \le \sqrt{\tfrac{2}{\Ceff}}\,\op{\Delta_S}\,\norm{\thetastar}$;
  \item[(ii)] (noise, expectation) conditional on $\Zhat_S$,
  $\E_e[\norm{x}^2]\le\sigma^2\tr(\Ghat^{-1})\le\tfrac{2\sigma^2K}{\Ceff}$;
  \item[(iii)] (noise, sub-exponential tail) conditional on $\Zhat_S$, for
  all $t\ge0$,
  $\PP_e\!\bigl(\norm{x}^2 \ge (1+t)\,\sigma^2\tr(\Ghat^{-1})\bigr)
   \le 2\exp\{-c\min(t^2,t)\}$.
\end{enumerate}
\end{lemma}

\begin{proof}[Proof of Lemma~\ref{lem:ls}]
Write $y_S = Z_S\thetastar + e_S$ and substitute $\Zhat_S R = Z_S + \Delta_S$:
\begin{equation}
  \Zhat_S^\top y_S
  = \Zhat_S^\top(Z_S\thetastar + e_S)
  = \Ghat\, R\,\thetastar - \Zhat_S^\top \Delta_S\,\thetastar
    + \Zhat_S^\top e_S .
\end{equation}
Rotating by $R^\top$ gives the decomposition~\eqref{eq:load-decomp}.

\emph{Item (i).} The singular values of
$\Ghat^{-1}\Zhat_S^\top$ are $1/\sqrt{\lambda_j(\Ghat)}$.  Thus, on the
safeguard event,
\[
 \op{\Ghat^{-1}\Zhat_S^\top}
 =\lambda_{\min}(\Ghat)^{-1/2}\le\sqrt{2/\Ceff},
\]
and therefore
\[
 \norm{b}\le\sqrt{2/\Ceff}\,\op{\Delta_S}\norm{\thetastar}.
\]

\emph{Item (ii).} Conditional on $\Zhat_S$, $x$ is a linear image of the
sub-Gaussian noise $e_S$ with covariance
$R^\top\Ghat^{-1}\Zhat_S^\top\operatorname{Cov}(e_S)\Zhat_S\Ghat^{-1}R
\preceq\sigma^2 R^\top\Ghat^{-1}R$ (using
$\operatorname{Cov}(e_S)\preceq\sigma^2I$), so
$\E_e[\norm{x}^2]=\tr(\operatorname{Cov}(x))
\le\sigma^2\tr(\Ghat^{-1})\le 2\sigma^2K/\Ceff$ (using
$\tr(\Ghat^{-1})\le 2K/\Ceff$).

\emph{Item (iii).} Write $\norm{x}^2=e_S^\top B e_S$ with
$B=\Zhat_S\Ghat^{-2}\Zhat_S^\top$; on the safeguard event
$\op{B}=\op{\Ghat^{-1}}\le2/\Ceff$ and
$\norm{B}_F^2=\tr(\Ghat^{-2})\le4K/{\Ceff}^2$. By Hanson--Wright
\cite{rudelson2013hansonwright}, for every $t\ge0$,
\begin{equation}
  \PP_e\!\Bigl(\bigl|\norm{x}^2-\E_e\norm{x}^2\bigr|\ge t\Bigr)
  \;\le\;2\exp\Bigl(-c\min\Bigl\{\frac{t^2}{\sigma^4\norm{B}_F^2},\
  \frac{t}{\sigma^2\op{B}}\Bigr\}\Bigr).
\end{equation}
The Hanson--Wright theorem is stated in terms of the sub-Gaussian norm. Our
variance-proxy convention implies $\|e_i\|_{\psi_2}\le C\sigma$, so its
$K^4$ and $K^2$ factors are absorbed into the displayed $\sigma^4$ and
$\sigma^2$ scales. Since
$\tr(\Ghat^{-1})\ge\op{\Ghat^{-1}}$ and
$\tr(\Ghat^{-1})^2\ge\tr(\Ghat^{-2})$, substituting a deviation
$t\sigma^2\tr(\Ghat^{-1})$ into the preceding inequality gives
\[
 \PP_e\!\left(\norm{x}^2\ge(1+t)\sigma^2\tr(\Ghat^{-1})\right)
 \le 2\exp\{-c\min(t^2,t)\},
\]
which is the claimed fixed-$K$ sub-exponential tail.
\end{proof}

\begin{corollary}[Load error in the two bottlenecks]\label{cor:load}
On the safeguard event, combining Lemma~\ref{lem:ls} with
Lemma~\ref{lem:submatrix} and Eq.~\eqref{eq:spectral},
\begin{equation}
  \frac{\E_e\norm{x}^2}{\norm{\thetastar}^2}
  \;\le\; \frac{C_1}{\GammaQ},
  \qquad
  \frac{\norm{b}^2}{\norm{\thetastar}^2}
  \;\le\; C_2'\,\frac{C_{\mathrm{spec}}}{\PsiQ},
\end{equation}
with $C_2'=2C_{\mathrm{proc}}^2/\Ceff$; since $\Ceff=\Theta(1)$ in the
frozen regime, $C_2'C_{\mathrm{spec}}$ is a fixed constant.
\end{corollary}

\subsection{Step 4: Prediction risk (combine)}
\label{sec:combine}

\begin{corollary}[Random holdouts are admissible]\label{cor:holdout}
If $\cH\subset[N]$ is a uniform random subset of size $|\cH|=\hzero N$,
independent of the data, then with probability $1-O(N^{-3})$ over the draw of
$\cH$,
\begin{equation}
  \op{Z_\cH^\top Z_\cH - \hzero I_K}
  \;\le\; c\,\mu\,K\,\sqrt{\frac{\log N}{|\cH|}}
  \;\le\;\rho\min\{\hzero,1-\hzero\}
\end{equation}
for all large $N$ and a fixed $\rho<1/4$. Consequently
$Z_\cH^\top Z_\cH\asymp\hzero I_K$ and, since $Z^\top Z=I_K$, the complement
satisfies
$Z_{[N]\setminus\cH}^\top Z_{[N]\setminus\cH}=I_K-Z_\cH^\top Z_\cH
\asymp(1-\hzero)I_K$, which is the quantitative source of the
$\Ceff/2$ safeguard threshold.
\end{corollary}

\begin{proof}
Fix a unit vector $u\in\R^K$ and set $x_i=(u^\top z_i)^2$. Then
$0\le x_i\le\mu K/N$ and $\sum_i x_i=1$. For a uniform sample of
$h=\hzero N$ indices without replacement, Hoeffding's comparison principle for
sampling without replacement \cite{hoeffding1963probability} gives the same
bounded-sum concentration order as independent sampling. Hence, for
$t=C\mu K\sqrt{\log N/N}$ and $C$ sufficiently large,
\[
 \PP\!\left(\left|\sum_{i\in\cH}x_i-\hzero\right|>t\right)
 \le 2N^{-4}.
\]
Take a fixed $1/4$-net of $S^{K-1}$, whose cardinality is at most $9^K=O(1)$.
A union bound and the standard net characterization of the operator norm give
\[
 \op{Z_\cH^\top Z_\cH-\hzero I_K}
 \le C'\mu K\sqrt{\frac{\log N}{N}}
 \le C''\mu K\sqrt{\frac{\log N}{|\cH|}}
\]
with probability $1-O(N^{-3})$. Since $\hzero$ and $1-\hzero$ are fixed
positive constants, the last quantity is eventually below
$\rho\min\{\hzero,1-\hzero\}$.
\end{proof}

\begin{lemma}[Prediction risk]\label{lem:predict}
On the safeguard event, the predictor $\hat y_j = \hat z_j^\top\thetahat_\star$
for $j\in\cH$ satisfies (for an admissible holdout, $Z_\cH^\top Z_\cH\asymp\hzero I_K$)
\begin{equation}
  \frac{\E_e\RH(\hat y)}{\Rfull}
  \;\le\; \frac{C_3}{\PsiQ} + \frac{C_4}{\GammaQ}
\end{equation}
for constants $C_3,C_4$ uniform over the fixed frozen-regime envelopes, and the target-noise tail is sub-exponential
with the same structure as Lemma~\ref{lem:ls}(iii).
\end{lemma}

\begin{proof}[Proof of Lemma~\ref{lem:predict}]
Let $\epsilon = R^\top\thetahat_\star - \thetastar = -b+x$ and
$\delta_j = R^\top\hat z_j - z_j$ (so that $\hat z_j^\top\thetahat_\star
=(z_j+\delta_j)^\top(\thetastar+\epsilon)$). Expand:
\begin{equation}
  \hat y_j - z_j^\top\thetastar
  = z_j^\top\epsilon + \delta_j^\top\thetastar + \delta_j^\top\epsilon .
\end{equation}
Using $(a+b+c)^2\le 3(a^2+b^2+c^2)$,
\begin{equation}
  \RH(\hat y) \;\le\; 3(T_1 + T_2 + T_3),
\end{equation}
where
$T_1=\tfrac1{|\cH|}\sum_j(z_j^\top\epsilon)^2$,
$T_2=\tfrac1{|\cH|}\sum_j(\delta_j^\top\thetastar)^2$, and
$T_3=\tfrac1{|\cH|}\sum_j(\delta_j^\top\epsilon)^2$.

\emph{Term $T_1$ (load error).} By admissibility of $\cH$,
$T_1=\tfrac1{|\cH|}\norm{Z_\cH\epsilon}^2\asymp\tfrac1N\norm{\epsilon}^2$ and
$\Rfull=\tfrac1{|\cH|}\norm{Z_\cH\thetastar}^2\asymp\tfrac1N\norm{\thetastar}^2$.
Since $\epsilon=-b+x$,
\begin{equation}
  \frac{\E_e T_1}{\Rfull}
  \;\asymp\;
  \frac{\E_e\norm{x}^2 + \norm{b}^2}{\norm{\thetastar}^2}
  \;\le\; \frac{C_1}{\GammaQ} + C_2'\,\frac{1}{\PsiQ}
\end{equation}
by Corollary~\ref{cor:load} (the bias $b$ is reference-data measurable, hence
constant under $\E_e$).

\emph{Term $T_2$ (state error).} With $\Delta_\cH$ the holdout submatrix of
$\Delta$,
\begin{equation}
  T_2 = \tfrac1{|\cH|}\norm{\Delta_\cH\thetastar}^2
      \le \op{\Delta_\cH}^2\,\frac{\norm{\thetastar}^2}{|\cH|}
      \le \op{\Delta}^2\,\frac{\norm{\thetastar}^2}{|\cH|}
      \lesssim \dId^2\,\frac{\norm{\thetastar}^2}{N}.
\end{equation}
Normalizing by $\Rfull\asymp\norm{\thetastar}^2/N$ gives
$T_2/\Rfull \lesssim \dId^2 \le C_{\mathrm{spec}}/\PsiQ$ by~\eqref{eq:spectral}.

\emph{Term $T_3$ (cross).} We have
$T_3 \le \op{\Delta_\cH}^2\norm{\epsilon}^2/|\cH|
\lesssim \dId^2\norm{\epsilon}^2/N$. On the nontrivial branch of the upper
bound, $\PsiQ\ge c_{\rm sg}^{-1}$ and
$\dId^2\le C_{\rm spec}/\PsiQ$. Choose the fixed safeguard constant
$c_{\rm sg}\le(2C_{\rm spec})^{-1}$; then $\dId^2\le1/2$. Therefore
\[
 \frac{\E_e T_3}{\Rfull}
 \lesssim \frac12\,
 \frac{\E_e\norm{\epsilon}^2}{\norm{\thetastar}^2}
 \lesssim \PsiQ^{-1}+\GammaQ^{-1}.
\]
Thus the cross term is quantitatively absorbed into the load/state rates rather
than introducing a third scale. The same multiplication by
$\dId^2\le1/2$ preserves the sub-exponential target-noise tail. On the
complementary low-$\PsiQ$ branch the clipped loss bound is already trivial.

Assembling, $\E_e\RH/\Rfull \lesssim 1/\PsiQ + 1/\GammaQ$, and the
sub-exponential tail follows from Lemma~\ref{lem:ls}(iii) because the only
target-noise dependence enters through $\norm{\epsilon}^2$, appearing in $T_1$
and in the cross term $T_3$ (which inherits the same $\norm{\epsilon}^2$ tail);
the state term $T_2$ is reference-data measurable.
\end{proof}

\begin{proof}[Proof of Proposition~\ref{prop:achieve}]
The estimator is constructive and shell-wise: it uses the \emph{observable} Gram
safeguard $\Ghat\succeq\tfrac{\Ceff}{2}I_K$ to choose between the least-squares
load estimate and the zero predictor. If $\PsiQ\ge c_{\mathrm{sg}}^{-1}$, the
safeguard succeeds with probability $1-O(N^{-3})$
(Lemma~\ref{lem:safeguard}) and Lemma~\ref{lem:predict} gives the two-layer
bound. If $\PsiQ<c_{\mathrm{sg}}^{-1}$, then
$C(\PsiQ^{-1}+\GammaQ^{-1})\ge C\,c_{\mathrm{sg}}\ge1$ for
$C\ge c_{\mathrm{sg}}^{-1}$, so $\LH\le1\le C(\PsiQ^{-1}+\GammaQ^{-1})$ holds
trivially. In both cases the bound is achieved by a constructive estimator with
an observable safeguard (the case split is only a proof-time analysis, not a
data-dependent rule).
\end{proof}

\section{Lower Bound}
\label{sec:lower}

We prove the lower bound in Theorem~\ref{thm:minimax}. Two independent sources
of hardness give two \emph{saturated} one-sided bounds; a max-composition then
yields the additive form. No joint packing is required.

\subsection{State-side lower bound (Fano)}
\label{sec:state-fano}

\begin{lemma}[Local tangent packing]\label{lem:packing}
Fix the load $\thetastar$. For any squared separation $\delta^2$ in the
admissible range there is a family $\cF$ of admissible instances with
$|\cF|=\exp(\Omega(N))$ states $\{Z^{(q)}\}$ (all satisfying the coherence
constraint), pairwise separated by at least $c\delta^2$ in normalized squared
prediction distance, and
with KL divergence to a reference instance bounded by
$O\!\bigl((N+A)\PsiQ\,\delta^2\bigr)$.
\end{lemma}

\begin{proof}[Givens-rotation packing]
By admissibility $\norm{Z_\cH\thetastar}^2\ge c_1\hzero\norm{\thetastar}^2$ for
a constant $c_1>0$, while two-sided incoherence bounds each holdout row by
$(z_j^\top\thetastar)^2\le\norm{z_j}^2\norm{\thetastar}^2
\le M\norm{\thetastar}^2/N$ with $M=O(1)$. Fix $a_0\in(0,c_1)$ and define
$\cJ=\{j\in\cH:(z_j^\top\thetastar)^2\ge a_0\norm{\thetastar}^2/N\}$. Decomposing
the total energy,
\begin{equation}
  c_1\hzero\norm{\thetastar}^2
  \;\le\;\sum_{j\in\cH}(z_j^\top\thetastar)^2
  \;\le\;|\cJ|\,\frac{M\norm{\thetastar}^2}{N}
        +|\cH|\,\frac{a_0\norm{\thetastar}^2}{N},
\end{equation}
so $|\cJ|\ge\frac{(c_1-a_0)\hzero}{M}N=:\tilde c N$. Each $j\in\cJ$ carries
$\Theta(\norm{\thetastar}^2/N)$ energy (bounded above by incoherence and below
by $a_0$). Pair the rows of $\cJ$ into $\lfloor|\cJ|/2\rfloor=\Omega(N)$ disjoint
pairs.

For each packing index $q$ and each pair $k$, pick a sign
$\epsilon_{q,k}\in\{\pm1\}$ (a Hamming-separated binary code) and apply the
$2\times2$ Givens rotation
\begin{equation}
  G(\epsilon_{q,k}\alpha)
  =\begin{pmatrix}\cos\alpha & \epsilon_{q,k}\sin\alpha\\
                 -\epsilon_{q,k}\sin\alpha & \cos\alpha\end{pmatrix}
\end{equation}
embedded on that pair, with identity on every other row. The resulting
$Q_q\in O(|\cH|)$ is exactly orthogonal, and we set
$Z^{(q)}_{\cH}=Q_q Z_\cH$ and $Z^{(q)}_{[N]\setminus\cH}=Z_{[N]\setminus\cH}$.
Then:
\begin{itemize}
  \item $Z^{(q)\top}Z^{(q)}=I_K$ (the holdout Gram is unchanged) and $\Theta$ is
  unchanged, so the nonzero singular values (in particular $\lambda_K$) are
  unchanged;
  \item the non-holdout rows are unchanged, so the target-calibration KL is
  exactly zero;
  \item each new row is $\cos\alpha\,z_j\pm\sin\alpha\,z_{j'}$, so its squared
  norm is at most
  $(\cos\alpha+\sin\alpha)^2\max\{\norm{z_j}^2,\norm{z_{j'}}^2\}=O(\mu K/N)$
  for a small constant $\alpha$; hence two-sided incoherence is preserved up to
  an absolute constant;
  \item let $L=\lfloor|\cJ|/2\rfloor$. Choose sign vectors
  $\epsilon_q\in\{\pm1\}^{L}$ from a Varshamov--Gilbert code
  \cite{tsybakov2009introduction}.  The Hamming distance is at least $L/4$ and
  the cardinality is at least $\exp(cL)=\exp(\Omega(N))$.
\end{itemize}
For a paired prediction vector $s=(a,b)^\top$, the two opposite rotations satisfy
\[
 \norm{G(\alpha)s-G(-\alpha)s}^2
 =4\sin^2\!\alpha\,(a^2+b^2).
\]
Every paired row lies in $\cJ$, so $a^2+b^2\ge
2a_0\norm{\thetastar}^2/N$ for the fixed threshold $a_0>0$ used above. Two
codewords differ on at least $L/4=\Omega(N)$ pairs; hence their holdout
prediction vectors have squared separation at least
$c\alpha^2\norm{\thetastar}^2$. Dividing by
$\norm{Z_\cH\thetastar}^2\asymp\norm{\thetastar}^2$ gives normalized
prediction separation $\delta^2\asymp\alpha^2$.  On the other hand, each
changed $2\times K$ row block contributes at most
$C\alpha^2\mu K/N$ to $\norm{Z^{(q)}-Z^{(q')}}_F^2$, so summing over at most
$O(N)$ pairs gives
$\norm{Z^{(q)}-Z^{(q')}}_F^2\le C\alpha^2$.

The only KL contribution is from the reference system.  The mask law is common
to all hypotheses; averaging the conditional Gaussian KL over that mask gives
\begin{align}
  D_{\mathrm{KL}}(P_q\|P_{q'})
  &=\frac{p}{2\sigma^2}
    \norm{(Z^{(q)}-Z^{(q')})\Theta^\top}_F^2 \\
  &\le \frac{p\lambda_1^2}{2\sigma^2}
       \norm{Z^{(q)}-Z^{(q')}}_F^2 \\
  &\le C(N+A)\PsiQ\alpha^2.
\end{align}
where $\lambda_1/\lambdaK=\kappa=O(1)$. This is the pairwise KL required by
Fano, and proves the lemma with $\delta^2\asymp\alpha^2$.
\end{proof}

\begin{lemma}[State lower bound]\label{lem:state-lb}
For every nonempty shell $\cM(\psi,\gamma)$, there is a state-side hard family
contained in that shell for which, for some shell-uniform constant $c_1>0$,
\begin{equation}
  \inf_{\hat y}\sup_{P\in\cM(\psi,\gamma)}
  \E_P\Bigl[\LH(\hat y)\Bigr]
  \;\ge\; c_1\,\min\Bigl\{1,\ \psi^{-1}\Bigr\}.
\end{equation}
\end{lemma}

\begin{proof}[Proof of Lemma~\ref{lem:state-lb} (prediction-to-testing)]
Let $v_q=Z^{(q)}_\cH\thetastar$ and choose the packing constant so that
$\norm{v_q-v_{q'}}^2/\norm{v_q}^2\ge4\delta^2$ for $q\ne q'$, with
$\delta^2\le1/4$. Given any predictor, decode to the nearest packing vector in
this normalized metric. If the decoder errs under $q$, then the ordinary
normalized prediction error is at least $\delta^2$; because
$\delta^2\le1$, this also implies $\LH\ge\delta^2$. Therefore Markov's
inequality gives
$\PP_q(\text{error})\le\E_q[\LH]/\delta^2$. Fano's inequality
\cite{cover2006elements,tsybakov2009introduction} gives the reverse lower bound
on the testing error, hence
\begin{equation}
  \inf_{\hat y}\sup_{P\in\cM(\psi,\gamma)}
  \E_P\Bigl[\LH(\hat y)\Bigr]
  \;\ge\; c\delta^2\Bigl(1 - \frac{\sup_{q,q'} D_{\mathrm{KL}} + \log 2}
                                    {\log|\cF|}\Bigr).
\end{equation}
The construction preserves $\lambda_K$, $\norm{\thetastar}$ and all
non-holdout target data. We now verify that every nonempty shell admits a
baseline with fixed slack. Fix the admissible holdout $\cH$ and its complement
$\cH^c$, and let $U_\cH\in\R^{|\cH|\times K}$ and
$U_{\cH^c}\in\R^{(N-|\cH|)\times K}$ be two flat (incoherent) orthonormal
frames with row norms at most a fixed constant multiple of $\sqrt{K/N}$. Set
$Z_\cH=\sqrt{h_0}\,U_\cH$ and $Z_{\cH^c}=\sqrt{1-h_0}\,U_{\cH^c}$; then
$Z^\top Z=I_K$ and $Z_\cH^\top Z_\cH=h_0I_K$, and the row incoherence holds
with strict constant margin. Take the right singular frame of $D$ also flat and
incoherent, put all $K$ reference singular values in a fixed
condition-number envelope, and rescale $\lambda_K$ so that $\Psi=\psi$
($\lambda_K$ is a free scale, so this is possible for every $\psi>0$).
Separately rescale $\|\theta_\star\|$ so that $\Gamma=\gamma$. The Givens
rotations below act only on the holdout block, so $Z_\cH^\top Z_\cH=h_0I_K$,
the row incoherence, $\lambda_K$, $\|\theta_\star\|$, and all non-holdout
target data are preserved, and the entire family remains in the same
fixed-width shell. Moreover $\log|\cF|=\Omega(N)$ and, uniformly on the shell,
$D_{\mathrm{KL}}=O((N+A)\psi\delta^2)$ under Gaussian reference noise.
Choosing
$\delta^2\asymp\min\bigl\{\delta_0^2,\ N/((N+A)\psi)\bigr\}$ makes the Fano
fraction at most $1/2$, giving
\begin{equation}
  \inf_{\hat y}\sup_{P\in\cM(\psi,\gamma)}
  \E_P\Bigl[\LH(\hat y)\Bigr]
  \;\ge\; c_1\min\Bigl\{\delta_0^2,\ \frac{N}{(N+A)\psi}\Bigr\}.
\end{equation}
With $N/(N+A)=\Theta(1)$ and $\delta_0^2=\Theta(1)$, the right side is
$\asymp c_1\min\{1,\psi^{-1}\}$.
\end{proof}

\subsection{Response-side lower bound (oracle-aided Gaussian)}
\label{sec:resp-fano}

\begin{lemma}[Response-side lower bound, saturated]\label{lem:resp-lb}
Fix a response shell $c_{\rm sh}\gamma\le\GammaQ\le C_{\rm sh}\gamma$.
Even when $Z$ and the target mask are revealed to the estimator while
$\thetastar$ remains unknown, the minimax clipped loss over this shell satisfies
\begin{equation}
  \inf_{\hat y}\sup_{\thetastar:\,\GammaQ\asymp\gamma}
  \E\Bigl[\LH(\hat y)\Bigr]
  \;\ge\; c_2\,\min\Bigl\{1,\ \gamma^{-1}\Bigr\}.
\end{equation}
\end{lemma}

\begin{proof}
Reveal both $Z$ and the target mask to the estimator; this can only make the
problem easier. On the $1-O(N^{-3})$ target-mask Gram event established in the
proof of Lemma~\ref{lem:safeguard},
$Z_S^\top Z_S\asymp\Ceff I_K$.  Conditional on any such mask and for Gaussian
target noise,
\[
 D_{\mathrm{KL}}(P_\theta\|P_{\theta'})
 =\frac{1}{2\sigma^2}(\theta-\theta')^\top Z_S^\top Z_S(\theta-\theta')
 \asymp\frac{\Ceff}{\sigma^2}\norm{\theta-\theta'}^2 .
\]
The event is independent of the load and has probability $1-O(N^{-3})$, so a
uniform conditional lower bound on it transfers to the unconditional risk up
to a fixed factor.

Choose a unit direction $e$ and a radius $\tau$ strictly inside the fixed-width
response shell, with
\[
  \tau^2=q_{\rm sh}\,\gamma\,K\sigma^2/\Ceff,
  \qquad c_{\rm sh}<q_{\rm sh}<C_{\rm sh}.
\]
Let $\eta_{\rm sh}>0$ be a sufficiently small constant depending only on the
fixed shell width and set
\[
  r=\eta_{\rm sh}\tau\min\{1,\gamma^{-1/2}\},\qquad
  \theta_0=\tau e,\qquad \theta_1=(\tau+r)e .
\]
Because $r/\tau\le\eta_{\rm sh}$, both loads remain in the same response shell
for every $\gamma>0$. Their KL divergence satisfies
\[
 D_{\mathrm{KL}}(P_{\theta_0}\|P_{\theta_1})
 \lesssim \frac{\Ceff r^2}{\sigma^2}
 = O\!\left(K\,\gamma\min\{1,\gamma^{-1}\}\right),
\]
uniformly in the frozen regime, where $K$ is bounded. Shrinking
$\eta_{\rm sh}$ if necessary, we therefore arrange
$D_{\mathrm{KL}}(P_{\theta_0}\|P_{\theta_1})\le1/8$; Pinsker's inequality then
gives $d_{\mathrm{TV}}(P_{\theta_0},P_{\theta_1})\le1/4$, so the
two-hypothesis testing error is at least a fixed absolute constant.
Admissibility of the holdout and comparability of $\norm{\theta_0}$ and
$\norm{\theta_1}$ give a two-hypothesis normalized prediction separation
\[
 d^2
 \asymp \frac{\norm{Z_\cH(\theta_1-\theta_0)}^2}
              {\norm{Z_\cH\theta_0}^2}
 \asymp \frac{r^2}{\tau^2}
 \asymp \min\{1,\gamma^{-1}\}.
\]
Taking $\eta_{\rm sh}$ small also ensures $d^2<1$, so clipping does not erase
this separation.  Le Cam's two-point inequality
\cite{tsybakov2009introduction}, together with the usual triangle reduction
from prediction to testing, therefore yields
\[
  \inf_{\hat y}\sup_{\thetastar:\,\GammaQ\asymp\gamma}
  \E[\LH(\hat y)]
  \ge c_2\min\{1,\gamma^{-1}\}.
\]
This single construction covers low, intermediate, and high SNR and also
covers $K=1$. Gaussian noise is an admissible subclass of the stated
sub-Gaussian model.
\end{proof}

\subsection{Combining the two lower bounds (max composition)}
\label{sec:combine-lb}

\begin{lemma}[Max inequality]\label{lem:maxineq}
For $a,b\ge0$,
\begin{equation}
  \max\bigl\{\min\{1,a\},\ \min\{1,b\}\bigr\}
  \;\ge\; \tfrac12\,\min\{1,\ a+b\}.
\end{equation}
\end{lemma}

\begin{proof}[Proof of Lemma~\ref{lem:maxineq}]
If $a+b\ge1$ then $\max\{a,b\}\ge1/2$, hence the left side is $\ge1/2$. If
$a+b<1$ then $\min\{1,a\}=a$, $\min\{1,b\}=b$, and
$\max\{a,b\}\ge(a+b)/2$.
\end{proof}

\begin{lemma}[Combined lower bound]\label{lem:combine-lb}
\begin{equation}
  \E^*(\psi,\gamma)
  \;\ge\; c\,\min\Bigl\{1,\ \psi^{-1}+\gamma^{-1}\Bigr\}.
\end{equation}
\end{lemma}

\begin{proof}[Proof of Lemma~\ref{lem:combine-lb}]
The class $\cM(\psi,\gamma)$ contains the shell-preserving state-side hard
family of Lemma~\ref{lem:state-lb} and the
response-side hard family of Lemma~\ref{lem:resp-lb} (vary $\thetastar$ only,
keeping $\PsiQ\asymp\psi$). Since $\E^*(\psi,\gamma)$ takes the supremum over
the whole class, it is at least each one-sided bound. Applying
Lemma~\ref{lem:maxineq} with $a=\psi^{-1}$, $b=\gamma^{-1}$ gives
\begin{equation}
  \E^*(\psi,\gamma)
  \;\ge\; \max\bigl\{c_1\min\{1,\psi^{-1}\},\ c_2\min\{1,\gamma^{-1}\}\bigr\}
  \;\ge\; c\,\min\{1,\ \psi^{-1}+\gamma^{-1}\}.
\end{equation}
\end{proof}

\begin{proof}[Proof of the lower bound in Theorem~\ref{thm:minimax}]
This is Lemma~\ref{lem:combine-lb}. The upper bound is Proposition~\ref{prop:achieve}
with the tail-to-expectation conversion (Section~\ref{sec:tail}).
\end{proof}

\section{External Results and Conditions}
\label{sec:external}

\begin{table}[ht]
\centering
\small
\begin{tabularx}{\linewidth}{@{}p{0.17\linewidth}p{0.18\linewidth}X p{0.18\linewidth}@{}}
\toprule
\textbf{Result} & \textbf{Where used} & \textbf{Condition checked} & \textbf{Status} \\
\midrule
Wedin \cite{wedin1972perturbation} & \S\ref{sec:spectral} & rank-$K$ gap against $\op{\widehat M-D}$ & closed via $\Psi_0$ large (small-error condition) \\
Bandeira--van Handel \cite{bandeira2016sharp} & \S\ref{sec:spectral} &
Cor.~3.12 + Rem.~3.13 on self-adjoint dilation after truncation/recentering &
closed under $pN\ge\log^3N$ \\
Keshavan et al.\ \cite{keshavan2010noisy} & state estimator ($\Psi>\Psi_0$) & Theorem 1.2 sample size, A1/A2, fixed-size mask, rescaling & conditions reduced explicitly \\
Hoeffding \cite{hoeffding1963probability} & Cor.~\ref{cor:holdout} & uniform sampling without replacement & fixed-$K$ net proof \\
Hanson--Wright \cite{rudelson2013hansonwright} & Lemma~\ref{lem:ls}(iii) & $\psi_2$ scale and quadratic-form norms & closed with $\sigma^4/\sigma^2$ scaling \\
Fano \cite{cover2006elements,tsybakov2009introduction} & \S\ref{sec:state-fano} & prediction-to-testing reduction, pairwise KL, code size & explicit Givens construction \\
Le Cam \cite{tsybakov2009introduction} & \S\ref{sec:resp-fano} & two loads remain in response shell and have $O(1)$ KL & explicit two-point construction \\
\bottomrule
\end{tabularx}
\caption{External results invoked by the proof and how their hypotheses are discharged.}
\label{tab:external}
\end{table}

\section{Proof Dependency Table}
\label{sec:dependency}

\begin{center}
\small
\renewcommand{\arraystretch}{1.2}
\begin{tabularx}{\linewidth}{@{}p{0.22\linewidth}p{0.22\linewidth}X p{0.17\linewidth}@{}}
\toprule
\textbf{Bound} & \textbf{Source} & \textbf{Depends on} & \textbf{Status} \\
\midrule
state lower $\min\{1,1/\PsiQ\}$ & Lemma~\ref{lem:state-lb} & $\Omega(N)$ Givens packing + Fano & closed \\
state upper $1/\PsiQ$ & Lemma~\ref{lem:predict}, $T_2$ & Bandeira--van Handel + Wedin/OptSpace & closed, high probability \\
response lower $\min\{1,1/\GammaQ\}$ & Lemma~\ref{lem:resp-lb} & oracle-aided Gaussian + Le Cam & closed \\
response upper $1/\GammaQ$ & Lemma~\ref{lem:ls}(ii) & LS bridge + Hanson--Wright & closed, in expectation \\
additive combine & Lemma~\ref{lem:combine-lb} & max inequality, no joint packing & closed \\
floor $\delta_N$ & \S\ref{sec:tail} & reference/mask bad events + clipping & explicit \\
\bottomrule
\end{tabularx}
\end{center}

\section{Tail-to-Expectation and the Floor \texorpdfstring{$\delta_N$}{delta-N}}
\label{sec:tail}

\begin{lemma}[Tail-to-expectation]\label{lem:tail}
On the event $\cE$ of Proposition~\ref{prop:achieve}, the sub-exponential tail
in the target noise integrates to a constant, so
$\E_e[\LH(\hat y)\,|\,\cE]\le C(\PsiQ^{-1}+\GammaQ^{-1})$. The complement of
$\cE$ has probability $O(N^{-3})$ and contributes at most $O(N^{-3})$ (the
clipped loss lies in $[0,1]$), giving
$\E[\LH(\hat y)]\le C(\PsiQ^{-1}+\GammaQ^{-1})+\delta_N$ with
$\delta_N=O(N^{-3})$.
\end{lemma}

\begin{proof}
For any nonnegative random variable $X$, $\E X=\int_0^\infty\PP(X>u)\,du$.
Applying this identity to the target-noise part of
Proposition~\ref{prop:achieve}(ii), whose tail multiplier is
\[
  2\exp\{-c\min(t^2,t)\},
\]
shows that its integral is an absolute constant. Hence the target-noise
contribution is $O(\GammaQ^{-1})$. The event
$\cE$ fails with probability $O(N^{-3})$ over the reference data and target
mask, and $0\le\LH\le1$, so its contribution is at most $O(N^{-3})$. This is
$\delta_N$.  When $\psi^{-1}+\gamma^{-1}<\delta_N$ the present proof does not
claim a two-sided $\asymp$ equivalence; the theorem records only the upper and
lower inequalities there.
\end{proof}

\bibliographystyle{plain}
\bibliography{references}

\end{document}